\documentclass[11pt,a4paper,reqno]{amsart}
\usepackage[T1]{fontenc}
\usepackage[utf8]{inputenc}
\usepackage{lmodern}
\usepackage{amssymb,mathtools}
\usepackage{microtype}
\usepackage[a4paper,textwidth=152mm,textheight=235mm,centering,headsep=17pt]{geometry}
\usepackage{xcolor}
\definecolor{ink}{rgb}{0.07,0.20,0.34}
\usepackage[unicode,colorlinks=true,linkcolor=ink,citecolor=ink,urlcolor=ink,
 bookmarksnumbered=true,pdfdisplaydoctitle=true]{hyperref}
\hypersetup{
 pdftitle={Nonclosedness of the pseudoholomorphic disc locus in real dimension eight},
 pdfauthor={Pierre Bonneau and Emmanuel Mazzilli},
 pdfsubject={Almost complex structures and real-analytic hypersurfaces},
 pdfkeywords={pseudoholomorphic disc, real-analytic hypersurface, separatrix, Levi form}}
\newtheorem{theorem}{Theorem}[section]
\newtheorem{proposition}[theorem]{Proposition}
\newtheorem{lemma}[theorem]{Lemma}
\theoremstyle{remark}
\newtheorem{remark}[theorem]{Remark}
\numberwithin{equation}{section}
\newcommand{\C}{\mathbb C}
\newcommand{\R}{\mathbb R}
\newcommand{\ds}{\mathrm d}
\newcommand{\dc}{\ds^c_{\!J}}
\newcommand{\p}{\partial}
\newcommand{\st}{\mathrm{st}}
\newcommand{\RR}{\operatorname{Re}}
\newcommand{\NI}{\textup{(NI)}}
\newcommand{\dd}{\,\ds}
\newcommand{\doi}[1]{\href{https://doi.org/#1}{\textup{doi:\,#1}}}
\DeclareMathOperator{\ord}{ord}
\DeclareMathOperator{\Span}{span}
\allowdisplaybreaks[1]
\title[A nonclosed pseudoholomorphic disc locus]
{Nonclosedness of the pseudoholomorphic disc locus\\
in real dimension eight}
\author[P. Bonneau]{Pierre Bonneau}
\author[E. Mazzilli]{Emmanuel Mazzilli}

\begin{document}
\begin{abstract}
We construct a real-analytic almost complex structure near the origin
of $\R^8$ for which a real hyperplane contains an immersed
pseudoholomorphic disc through every point off a real line. At each
point of the line, every disc germ in the hyperplane is constant,
even when ramification is allowed. This answers a question of
Mazzilli in the negative. We lift the trajectories of a holomorphic
vector field on $\C^3$ with no analytic separatrix. By polarizing
the equation for a lift, we show that a nonconstant disc through an
exceptional point would project onto a separatrix. We add exponential
terms to the lifting form solely to exclude higher-dimensional
invariant submanifolds in the hyperplane.
\end{abstract}
\maketitle

\section{Introduction and main result}\label{sec:intro}

Let $M$ be a real-analytic hypersurface in a real-analytic almost
complex manifold $(U,J)$. A $J$-holomorphic disc germ in $M$ centred
at $p$ is a map germ $u\colon(\C,0)\to (U,p)$ with image in $M$ and
$\ds u\circ i=J\circ\ds u$. We consider the locus
\[
 H_J(M)=\{p\in M \mid \text{a nonconstant $J$-holomorphic disc germ
 in $M$ passes through $p$}\}.
\]
We allow $\ds u(0)=0$. We write $H=H_J(M)$ when the pair is fixed
and take closures in $M$.

Suppose that $p_\nu\in H$ and $p_\nu\to p\in M$. Must there be a
nonconstant disc in $M$ through $p$? Mazzilli posed this question in
\cite[\S 3, question~(2), p.~332]{M06}. We give a negative answer
for a single real-analytic pair $(M,J)$ in real dimension eight.

We say that $(M,J)$ satisfies \emph{strong \NI} if $M$ contains no germ
of a smooth submanifold $S$ of real dimension greater than two with
$J(TS)=TS$. The requirement that $S$ lie in $M$ is part of the definition.

\begin{theorem}\label{thm:main}
On some product neighbourhood $U$ of $0$ in
$\R^8=\C^3\times\R_t\times\R_s$ there exists a real-analytic almost
complex structure $J$ with the following properties. For
\[
 M=U\cap\{s=0\},\qquad E_0=M\cap\{z=0\},
\]
one has
\begin{equation}\label{eq:locus}
       H_J(M)=M\setminus E_0,\qquad \overline{H_J(M)}^{\,M}=M.
\end{equation}
Every point of $M\setminus E_0$ lies on an immersed disc in $M$.
The pair $(M,J)$ satisfies strong \NI, and the Levi form of $M$
vanishes along $E_0$. The Nijenhuis tensor of $J$ is nowhere zero
on $U$, and $\varphi(z,t,s)=\lVert z\rVert^2+t^2+s^2$ is strictly
$J$-plurisubharmonic there.
\end{theorem}

In this example $H$ is the open dense semianalytic set
$\{\lVert z\rVert^2>0\}\cap M$. Every point of the exceptional
line is a limit of centres of immersed discs, although it is not the
centre of any nonconstant disc in $M$. No pseudoconvexity assumption
is made.

\subsection{The integrable case}
In a complex manifold, $H$ is closed for every real-analytic hypersurface.
Indeed, a nonconstant holomorphic disc germ has a complex analytic
curve germ as its image. Conversely, a positive-dimensional complex
analytic germ contains a curve germ through the base point, and the
normalization of a branch gives a disc. This explains why ramified
parametrizations enter the definition of $H$.

Diederich and Mazzilli \cite[Theorem~1.1]{DM} proved closedness
for closed real-analytic subsets of open sets in $\C^n$ using Segre
varieties, volume estimates and Bishop's theorem. Their result applies
in local charts. Adamus, Randriambololona and Shafikov
\cite[Proposition~3.2 and Theorem~1.1]{ARS} gave a proof of closedness using Segre varieties alone and obtained a
stronger conclusion. For every $d\geq1$, the set of points at which
the real-analytic set contains a complex analytic germ of dimension $d$
is closed and semianalytic.

For a smooth real-analytic hypersurface one can also argue by type.
D'Angelo's openness theorem \cite[Theorem~6.2]{DA82} implies that a limit
of points of $H$ has infinite D'Angelo $1$-type. Real analyticity then
gives a complex curve germ through the limit point. For this last
implication see D'Angelo \cite[\S 3.3.3, Theorem~4]{DA93} and the
self-contained proof in \cite[Proposition~A.8]{ARS}.

\subsection{The almost complex case}
In real dimension four, Mazzilli \cite{M09} proved that the disc locus
is closed. In real dimension six, Alexandre and Mazzilli \cite{AM}
showed that even at constant Levi rank a prescribed Levi-null vector
need not be the tangent vector of a disc in the hypersurface. The
question here asks whether any nonconstant disc passes through a limit
point, with no tangent direction prescribed.
Bonneau and Mazzilli \cite{BM} studied this existence problem by means
of exterior differential systems.

We start with a holomorphic vector field $X$ on $(\C^3,0)$ with an
isolated zero and no analytic separatrix \cite{GL}. We lift its regular
trajectories to $M$. Over the singularity, three coefficient comparisons
in the polarized lifting equation force the projection of any disc to
be tangent to $X$, regardless of the multiplicity of the disc.

The form $\alpha_0$ in \eqref{eq:base} already gives \eqref{eq:locus}.
In Section~\ref{sec:ni} we introduce exponential terms
\emph{only to ensure strong \NI}. Section~\ref{sec:compact} explains
why the strategy of first proving local closedness to deduce
$H=\varnothing$ on compact hypersurfaces fails in this dimension.

\section{Horizontal lifts and their curvature}\label{sec:lift}

Let $B$ be a ball about $0$ in $\C^3$ and $I$ an open interval about
$0$ in $\R$. Set $U=B\times I\times I$ and let $\pi(z,t,s)=z$.
We identify forms on $B$ with their pullbacks by $\pi$.
For a real-valued real-analytic one-form $\alpha$ on $B$, set
\[
  \theta=\ds t-\alpha,\qquad v^h=v+\alpha_z(v)\p_t
       \quad (v\in T_zB).
\]
The horizontal space, together with $\R\p_t$ and $\R\p_s$, gives a
direct sum decomposition of $TU$. Define $J=J_\alpha$ by
\begin{equation}\label{eq:J}
 J(v^h)=(iv)^h,\qquad J\p_t=\p_s,\qquad J\p_s=-\p_t.
\end{equation}
This real-analytic endomorphism squares to $-\mathrm{Id}$. In particular,
\begin{equation}\label{eq:hor}
 \ds\pi\circ J=i\circ\ds\pi,\qquad
 T^JM:=TM\cap JTM=\ker(\theta|_{TM}).
\end{equation}
At each point of $M$, $\ds\pi$ identifies $T^JM$ complex linearly
with the tangent space of the base.

\begin{lemma}[Lifting criterion]\label{lem:lift}
A disc $u=(\gamma,\tau,0)$ in $M$ is $J_\alpha$-holomorphic if and only
if $\gamma$ is holomorphic and $\ds\tau=\gamma^*\alpha$.
In particular, a holomorphic germ $\gamma$ lifts through any prescribed
point of $M$ over $\gamma(0)$ if and only if
\begin{equation}\label{eq:closed}
                      \gamma^*\ds\alpha=0.
\end{equation}
The lift is nonconstant precisely when $\gamma$ is nonconstant.
\end{lemma}

\begin{proof}
For a $J_\alpha$-holomorphic disc in $M$, the image of $\ds u$ lies
in $T^JM$. Both assertions about $\gamma$ and $\tau$ follow from
\eqref{eq:hor}. Conversely, $\ds\tau=\gamma^*\alpha$ says that
$\ds u$ is the horizontal lift of $\ds\gamma$, so \eqref{eq:J}
gives the disc equation. The Poincaré lemma on a sufficiently small
disc gives a real-valued primitive of $\gamma^*\alpha$ under
\eqref{eq:closed}. Its additive constant fixes the initial height.
If $\gamma$ is constant, $\ds\tau=0$.
\end{proof}

The next lemma isolates the role of the first jet of $\alpha$.

\begin{lemma}\label{lem:jet}
Suppose $\alpha(0)=0$ and
\begin{equation}\label{eq:jet}
       (\ds\alpha)_0=\RR(\ds z_2\wedge\ds z_3).
\end{equation}
After shrinking $U$, the Nijenhuis tensor of $J_\alpha$ is nowhere
zero, the Levi form of $M$ vanishes along $E_0$, and $\varphi$ in
Theorem~\ref{thm:main} is strictly $J_\alpha$-plurisubharmonic.
Moreover, $\ds\alpha(\p_{z_2},\p_{z_3})\ne0$ throughout $B$.
\end{lemma}

\begin{proof}
Extend horizontal lifting complex linearly. The fields
$Z_j=(\p_{z_j})^h$ are of type $(1,0)$ for $J_\alpha$. As $\alpha$
is independent of $t$ and $s$,
\[
 [Z_2,Z_3]=\ds\alpha(\p_{z_2},\p_{z_3})\,\p_t.
\]
The coefficient is $1/2$ at $z=0$, so it stays nonzero on a smaller
ball. This also proves the last assertion of the lemma. Since $\p_t$
has a nonzero $(0,1)$ component, the bracket has a nonzero $(0,1)$
component at every point. Equivalently, the Nijenhuis tensor is nonzero
there.

Use the convention $\dc f=-\ds f\circ J$. For the defining function
$\rho=s$, \eqref{eq:J} gives $\dc\rho=-\theta$, hence
$\ds\dc\rho=\ds\alpha$. At $z=0$ the two-form in \eqref{eq:jet}
has type $(2,0)+(0,2)$ on the base. Thus
\[
 \mathcal L^J_\rho(v^h)=\ds\dc\rho(v^h,Jv^h)
             =\ds\alpha(v,iv)=0.
\]
This is the vanishing of the Levi form, although the two-form itself
is nonzero.

Finally $J(0)=J_{\st}$ and $\ds\varphi(0)=0$. Terms involving first
derivatives of $J$ therefore vanish at $0$, and
\[
       (\ds\dc\varphi)_0(v,Jv)=4\lVert v\rVert^2.
\]
Continuity on the unit sphere gives strict positivity on a smaller $U$.
\end{proof}

\section{A vector field without a separatrix}\label{sec:field}

By the theorem of Gómez-Mont and Luengo \cite{GL}, there is a
holomorphic vector field germ
\[
        X=\sum_{j=1}^3 X_j(z)\,\p_{z_j}
\]
on $(\C^3,0)$ with an isolated zero at $0$ and no analytic separatrix.
Here a separatrix is an irreducible complex analytic curve germ through
$0$ tangent to $X$ at its regular points away from $0$. The curve may
be singular at $0$. Choose $B$ so that $X$ is defined there and has
no other zero. Set
\begin{equation}\label{eq:beta}
 \beta_1=X_1\dd z_2-X_2\dd z_1,\quad
 \beta_2=X_1\dd z_3-X_3\dd z_1,\quad
 \beta_3=X_2\dd z_3-X_3\dd z_2 .
\end{equation}
Their values on $v\in T_z^{1,0}B$ are the three minors of the matrix
with columns $X(z)$ and $v$. Consequently
\begin{equation}\label{eq:kernel}
 \beta_k(X)=0,\qquad
 \bigcap_{k=1}^3\ker\beta_k(z)=\C X(z)\quad (z\ne0).
\end{equation}

For $1\le k\le3$ put $Q_k(z)=\sum_{\ell=1}^3|z_\ell|^{2k}$.
Our basic form is
\begin{equation}\label{eq:base}
       \alpha_0=\RR\Bigl(z_2\dd z_3+\sum_{k=1}^3 Q_k\beta_k\Bigr).
\end{equation}
The term $z_2\dd z_3$ controls the first jet. Its pullback by any
holomorphic disc is closed. The three weights $Q_k$ will force the
three minors in \eqref{eq:beta} to vanish in succession for a disc
through the origin.

To keep the later choice of perturbation separate, let
$F=(F_1,F_2,F_3)$ be any triple of complex-valued real-analytic functions
on $B$ and set
\begin{equation}\label{eq:freedom}
      \alpha_F=\alpha_0+
      \RR\Bigl(|z_1|^8\sum_{k=1}^3 F_k\beta_k\Bigr).
\end{equation}
Since $X(0)=0$, the coefficients of $Q_k\beta_k$ vanish to order at
least $2k+1$, and those of the added term to order at least nine.
Thus Lemma~\ref{lem:jet} applies for every $F$, including $F=0$.

\section{Determination of the disc locus}\label{sec:discs}

\begin{proposition}\label{prop:all}
For every $F$ in \eqref{eq:freedom},
$H_{J_{\alpha_F}}(M)=M\setminus E_0$.
There is an immersed disc through each point of this complement.
\end{proposition}

\begin{proof}
Write $\alpha=\alpha_F$. Fix $(z^0,t^0,0)\in M$ with $z^0\ne0$.
The holomorphic solution of $\gamma'=X(\gamma)$ with
$\gamma(0)=z^0$ is regular near $0$. By \eqref{eq:kernel},
$\gamma^*\beta_k=0$ for all $k$. It follows that
\[
             \gamma^*\alpha=\RR(\gamma_2\dd\gamma_3)
\]
is closed, as the real part of a holomorphic one-form on a disc.
Lemma~\ref{lem:lift} gives the required immersed lift with initial
height $t^0$.

Conversely, suppose that a nonconstant disc in $M$ passes through
$(0,t^0,0)$. Its projection $\gamma$ is a nonconstant holomorphic
germ with $\gamma(0)=0$ and $\gamma^*\ds\alpha=0$. Write
\[
 \gamma(\zeta)=a\zeta^m+O(\zeta^{m+1}),
 \qquad a\in\C^3\setminus\{0\},\qquad m=\ord_0\gamma\ge1,
\]
where the order is the minimum of the orders of the components.
Define the holomorphic functions $b_k$ by
\[
 \gamma^*\beta_k=b_k(\zeta)\dd\zeta,\qquad
 b_k(\zeta)=\beta_k\bigl(\gamma(\zeta)\bigr)\bigl(\gamma'(\zeta)\bigr).
\]
Since $X(0)=0$, one has $\ord_0 b_k\ge 2m-1$, with
$\ord_0 0=+\infty$.

\smallskip
\noindent\emph{Polarization.}
For a holomorphic germ $h$ set $h^*(w)=\overline{h(\bar w)}$.
Replace $\bar\zeta$ by an independent complex variable $w$ in the
convergent real-analytic expansions. For a polarized coefficient $f$
write $f^\dagger(\zeta,w)=\overline{f(\bar w,\bar\zeta)}$.
The closedness of $\RR(f(\zeta,\bar\zeta)\dd\zeta)$ is equivalent to
\[
                      \p_w f=\p_\zeta f^\dagger .
\]
Indeed, on $w=\bar\zeta$ the exterior derivative of
$2\RR(f\dd\zeta)$ has coefficient $\p_\zeta f^\dagger-\p_w f$ in
front of $\ds\zeta\wedge\ds\bar\zeta$. Uniqueness of the real-analytic
expansion then gives the identity in the two independent variables.

The initial holomorphic term in \eqref{eq:base} contributes zero.
The terms involving $Q_k$ give, respectively,
\begin{align*}
 L(\zeta,w)&=\sum_{k,\ell=1}^{3}
       \gamma_\ell(\zeta)^k b_k(\zeta)
       \p_w\bigl((\gamma_\ell^*(w))^k\bigr),\\
 R(\zeta,w)&=\sum_{k,\ell=1}^{3}
       \p_\zeta\bigl(\gamma_\ell(\zeta)^k\bigr)
       (\gamma_\ell^*(w))^k b_k^*(w).
\end{align*}
Let $G_k(\zeta,w)$ denote the polarization of $F_k\circ\gamma$.
The added coefficient in \eqref{eq:freedom} polarizes to
\[
 T(\zeta,w)=\gamma_1(\zeta)^4(\gamma_1^*(w))^4
                    \sum_{k=1}^3 G_k(\zeta,w)b_k(\zeta).
\]
Both $T$ and $T^\dagger$ are divisible by $w^{4m}$, also when
$\gamma_1\equiv0$. Consequently the equation is
\begin{equation}\label{eq:polar}
 L-R+E=0,\qquad
 E=\p_wT-\p_\zeta T^\dagger\in w^{4m-1}\C\{\zeta,w\}.
\end{equation}

\smallskip
\noindent\emph{Successive coefficients.}
Assume inductively that $b_1,\ldots,b_{k-1}$ vanish identically, with
no assumption for $k=1$. Compare the coefficients of $w^{km-1}$
in \eqref{eq:polar}. For each remaining index $r\ge k$ the terms of
$R$ have $w$-order at least $rm+2m-1>km-1$. In $L$ the terms with
$r>k$ have order at least $rm-1>km-1$. Since $k\le3$, the error $E$
does not contribute. The coefficient in question is therefore
\begin{equation}\label{eq:coeff}
        km\,b_k(\zeta)\sum_{\ell=1}^3
                  \overline{a_\ell}^{\,k}\gamma_\ell(\zeta)^k=0 .
\end{equation}
The sum in \eqref{eq:coeff} cannot vanish identically, since
\[
 \sum_{\ell=1}^3 \overline{a_\ell}^{\,k}\gamma_\ell(\zeta)^k
 =\Bigl(\sum_{\ell=1}^3 |a_\ell|^{2k}\Bigr)\zeta^{km}
       +O(\zeta^{km+1}).
\]
The ring $\C\{\zeta\}$ is an integral domain. Thus $b_k=0$.
Taking $k=1,2,3$ in turn gives
\begin{equation}\label{eq:wedge}
                    X(\gamma)\wedge\gamma'=0 .
\end{equation}

\smallskip
\noindent\emph{The image germ.}
Choose a component of $\gamma$ of order $m$ and put it first.
After a holomorphic change of parameter it equals $\zeta^m$, since
its unit factor admits a local $m$th root. Let $D_r=\{|\zeta|<r\}$.
For small $r$ the map
\[
      \gamma\colon D_r\longrightarrow D_{r^m}\times\C^2
\]
is finite and proper, since its first component already has both
properties as a map to $D_{r^m}$. Remmert's proper mapping theorem
gives an analytic curve germ. It is irreducible, since a decomposition
into two proper analytic subgerms would pull back to such a decomposition
of $(\C,0)$. For $\zeta\ne0$, the first component has nonzero derivative
and $X(\gamma(\zeta))\ne0$. By \eqref{eq:wedge} the image curve is
tangent to $X$ at its regular points away from $0$. This gives the
forbidden separatrix.

This argument applies to every $m\ge1$ and every initial height $t^0$.
\end{proof}

\begin{remark}\label{rem:formal}
The coefficient argument from \eqref{eq:polar} to \eqref{eq:wedge}
works in the formal power series ring as well. The final step uses the
convergence of the parametrization. The absence of an analytic
separatrix alone does not justify a claim about formal separatrices.
\end{remark}

\section{Excluding higher-dimensional invariant submanifolds}\label{sec:ni}

We now choose $F$ for the sole purpose of ensuring strong \NI.
Proposition~\ref{prop:all} has already determined the disc locus for
$F=0$ and for every perturbation of the form \eqref{eq:freedom}.

List nine holomorphic one-forms by setting, for $1\le k\le3$,
\[
      \eta_k=\beta_k,\qquad
      \eta_{k+3}=z_2\beta_k,\qquad
      \eta_{k+6}=z_3\beta_k .
\]
Choose distinct positive real numbers $\lambda_1,\ldots,\lambda_9$,
for instance $\lambda_j=j$. Put
\begin{equation}\label{eq:alpha}
  P_j=|z_1|^8\exp(\lambda_j|z_1|^2),\qquad
  \alpha=\alpha_0+\RR\Bigl(\sum_{j=1}^9 P_j\eta_j\Bigr).
\end{equation}
In \eqref{eq:freedom} this amounts to taking
\[
 F_k=e^{\lambda_k|z_1|^2}+z_2 e^{\lambda_{k+3}|z_1|^2}
                   +z_3 e^{\lambda_{k+6}|z_1|^2}.
\]
The factor $|z_1|^8$ keeps the perturbation out of the three
coefficient comparisons.
The distinct exponential factors will allow us to separate the nine
one-forms on a hypothetical complex surface.

\subsection{Projection to the base}
Let $J=J_\alpha$ for \eqref{eq:alpha}. Suppose $S\subset M$ is a germ
of a smooth $J$-invariant submanifold of real dimension greater than
two. Its dimension is four or six. By \eqref{eq:hor},
$TS\subset T^JM$, so $\ds\pi$ is injective on $TS$.
After restricting to a smaller germ, $\pi|_S$ is an embedding and its
image has complex tangent spaces. This image is a complex submanifold
of $B$. Indeed, a local graph over its complex tangent plane has a
complex-linear differential at every point, hence satisfies the
Cauchy--Riemann equations.

Since $\theta|_S=0$, one has $\ds\alpha|_{\pi(S)}=0$.
In real dimension six the image is open in $B$ and contains a complex
surface. In either dimension we obtain a smooth complex surface
$V\subset B$ on which
\begin{equation}\label{eq:surf}
                        (\ds\alpha)|_V=0.
\end{equation}
We will derive a contradiction using only the $(2,0)$ component of
this equation.

If $z_1|_V$ is constant, $V$ is locally open in a plane $\{z_1=c\}$.
On that plane the coefficient of $\ds z_2\wedge\ds z_3$ in
$(\ds\alpha)^{2,0}$ is nonzero by Lemma~\ref{lem:jet}, contradicting
\eqref{eq:surf}.

\subsection{Separation of exponential terms}
For the nonconstant case we use the following elementary fact.

\begin{lemma}\label{lem:exp}
Let $\mu_1,\ldots,\mu_r$ be distinct complex numbers. If
$\sum_{j=1}^r p_j(\xi)e^{\mu_j\xi}=0$ on a nonempty open subset of
$\C$, with $p_j\in\C[\xi]$, then all $p_j$ vanish.
\end{lemma}

\begin{proof}
Choose an integer $d$ larger than the degrees of the nonzero
polynomials. For fixed $i$, apply
$\prod_{j\ne i}(\p_\xi-\mu_j)^d$ to the identity. All terms but
the $i$th disappear. Dividing by $e^{\mu_i\xi}$ gives
\[
             \prod_{j\ne i}(\p_\xi+\mu_i-\mu_j)^d p_i=0 .
\]
For $c\ne0$, $\p_\xi+c$ is injective on polynomials, as is seen
from the leading coefficient. Thus $p_i=0$ for every $i$.
\end{proof}

Suppose now that $z_1|_V$ is nonconstant. Choose a nonempty coordinate
polydisc on $V$ with holomorphic coordinates $(x,y)$ such that
$x=z_1|_V$, $x\ne0$ and $\ds x\ne0$. Indeed, near a regular point
of $z_1|_V$ its image is open, so we may choose a regular point
with nonzero value. All forms below are restricted to this polydisc.
Twice the $(2,0)$ part of \eqref{eq:surf} is
\begin{equation}\label{eq:twozero}
 \ds z_2\wedge\ds z_3
 +\sum_{k=1}^3\p(Q_k\beta_k)
 +\sum_{j=1}^9\p(P_j\eta_j)=0.
\end{equation}
Here $\p$ acts on the complex surface $V$. Holomorphicity of $\eta_j$
gives
\[
 \p(P_j\eta_j)
   =x^4\bar x^4 e^{\lambda_j x\bar x}
     \left[\ds\eta_j+
       \left(\frac4x+\lambda_j\bar x\right)\ds x\wedge\eta_j\right].
\]
Write
\[
 \ds\eta_j=u_j\dd x\wedge\ds y,\qquad
 \ds x\wedge\eta_j=v_j\dd x\wedge\ds y
\]
with holomorphic coefficients $u_j,v_j$. Polarize \eqref{eq:twozero}
by replacing $(\bar x,\bar y)$ with independent variables $(\xi,\nu)$.
After shrinking once, the identity holds on a product of the coordinate
polydisc and its conjugate. Fix $\nu=\nu_0$ in the second polydisc.
The coefficient of $\ds x\wedge\ds y$ now reads
\begin{equation}\label{eq:exp}
 R_{x,y}(\xi)+\sum_{j=1}^9 e^{\lambda_j x\xi}\xi^4
            \bigl(A_j(x,y)+\xi B_j(x,y)\bigr)=0,
\end{equation}
where
\begin{equation}\label{eq:AB}
         A_j=x^4u_j+4x^3v_j,\qquad B_j=\lambda_j x^4v_j .
\end{equation}

The key point is that all functions $R_{x,y}$ lie in a
\emph{fixed finite-dimensional space} of holomorphic functions of $\xi$.
Indeed, writing $z_\ell=z_\ell(x,y)$ on $V$, we have
\[
  \p(Q_k\beta_k)=\sum_{\ell=1}^3
          \overline{z_\ell(x,y)}^{\,k}\,\p(z_\ell^k\beta_k).
\]
Thus, with $z_\ell^*(\xi,\nu)=\overline{z_\ell(\bar\xi,\bar\nu)}$,
the first two terms of \eqref{eq:twozero} contribute to the space
\begin{equation}\label{eq:W}
 W=\Span_{\C}\bigl(\{1\}\cup
      \{z_\ell^*(\,\cdot\,,\nu_0)^k\mid 1\le\ell,k\le3\}\bigr),
      \qquad \dim_\C W\le10.
\end{equation}

Suppose some $A_j$ or $B_j$ is nonzero at a point. Choose a smaller
polydisc on which that coefficient never vanishes. Fix $y=y_0$
there and choose eleven values $x_1,\ldots,x_{11}$ such that the sets
\[
                 \{\lambda_j x_n\mid 1\le j\le9\}
                 \qquad (1\le n\le11)
\]
are pairwise disjoint. At each step only finitely many values
$x_n=(\lambda_k/\lambda_j)x_{n'}$ with $n'<n$ are excluded.
Within each set the exponents are distinct since $x_n\ne0$.

By Lemma~\ref{lem:exp} the eleven exponential sums in \eqref{eq:exp}
at $(x_n,y_0)$ are nonzero and linearly independent on the common
$\xi$-disc. In fact, a linear relation would combine terms with
pairwise distinct exponents, with at least one nonzero polynomial
in each group. Yet \eqref{eq:exp} places all eleven sums in $W$,
contradicting \eqref{eq:W}. Hence every $A_j$ and $B_j$ vanishes.
By \eqref{eq:AB}, $x\ne0$ and $\lambda_j\ne0$ give
\begin{equation}\label{eq:wedges}
          \ds\eta_j=0,\qquad \ds z_1\wedge\eta_j=0
                       \qquad (1\le j\le9).
\end{equation}

\subsection{The dimension contradiction}
For each $k$ the list of $\eta_j$ contains $\beta_k,z_2\beta_k$
and $z_3\beta_k$. The Leibniz rule gives
\[
    \ds z_\ell\wedge\beta_k
       =\ds(z_\ell\beta_k)-z_\ell\dd\beta_k=0
                   \quad(\ell=2,3).
\]
The case $\ell=1$ follows directly from \eqref{eq:wedges}.
The restrictions of $\ds z_1,\ds z_2,\ds z_3$ span the complex
cotangent space of $V$ at every point. A one-form on a complex
surface whose wedge product with every cotangent vector vanishes
must be zero. Thus all three $\beta_k$ vanish on the chosen patch.
There $z_1\ne0$, so \eqref{eq:kernel} yields
\[
              T_z^{1,0}V\ \subset\ \C X(z),
\]
which is impossible for a complex surface. This excludes $S$ and
proves strong \NI.

\begin{proof}[Proof of Theorem~\ref{thm:main}]
Use \eqref{eq:J} with the form \eqref{eq:alpha}. Lemma~\ref{lem:jet}
gives the Nijenhuis, Levi and plurisubharmonicity assertions on a
sufficiently small product neighbourhood. Proposition~\ref{prop:all}
gives \eqref{eq:locus} since $E_0$ is the part of the $t$-axis in $M$.
The preceding argument proves the remaining assertion.
\end{proof}

\begin{remark}
This also excludes any real-analytic subset of $M$ with a nonempty
$J$-invariant smooth stratum of dimension greater than two, by
restriction to that stratum. The condition $S\subset M$ is essential.
In the ambient space, the inverse image under $\pi$ of a complex line
meeting $B$ is a $J$-invariant submanifold of real dimension four,
by \eqref{eq:hor}.
\end{remark}

\begin{remark}[The Camacho--Sad obstruction in $\C^3$]\label{rem:CS}
In complex dimension three, the analogue of \eqref{eq:J} has base
$B\subset\C^2$ and ambient coordinates $(z,t+is)$. Suppose that all
regular trajectories of a holomorphic vector field $Y$ on $B$ with
an isolated zero at $0$ lift locally to discs in $M=\{s=0\}$.
Then $H_{J_\alpha}(M)=M$ near the origin. Indeed, the Camacho--Sad
separatrix theorem \cite{CS} gives an invariant analytic curve through
$0$. Let $\gamma\colon(\C,0)\to(B,0)$ be the normalization map of
a separatrix. Away from the origin it locally parametrizes regular
trajectories, so $\gamma^*\ds\alpha=0$ there by Lemma~\ref{lem:lift}.
The identity extends across $0$ by continuity. The same lemma thus
lifts $\gamma$ through every $(0,t_0,0)$, even if $\gamma'(0)=0$.
This obstruction applies to every $\alpha$ preserving the lifts of
regular trajectories. It gives no general closedness theorem for
arbitrary almost complex structures in real dimension six.
\end{remark}

\newpage
\section{The compact case and the role of closedness}\label{sec:compact}

For compact real-analytic hypersurfaces in $\C^n$, the conclusion
$H=\varnothing$ of Diederich and Forn{\ae}ss \cite{DF} also follows
from local closedness and the next observation with $\psi(z)=\lVert z\rVert^2$.

\begin{proposition}\label{prop:compact}
Let $M$ be a compact smooth hypersurface in an almost complex
manifold $(U,J)$. Suppose $\psi$ is a $C^2$ strictly
$J$-plurisubharmonic function on a neighbourhood of $M$. Then
\[
                  H_J(M)\text{ is closed in }M
                 \quad\Longleftrightarrow\quad H_J(M)=\varnothing.
\]
\end{proposition}

\begin{proof}
Suppose $H$ is nonempty and closed. By compactness, $\psi|_H$ attains a
maximum at some $p\in H$. Choose a nonconstant $J$-holomorphic disc
$u$ on a connected disc $D$ about $0$ with $u(0)=p$ and $u(D)\subset M$.
Every $q\in u(D)$ belongs to $H$. Indeed, if the germ of $u$ were
constant at every point of $u^{-1}(q)$, this nonempty closed fibre
would also be open in $D$, forcing $u$ to be constant.

It follows that $\psi\circ u$ attains an interior maximum at $0$.
In the parameter $\zeta=x+iy$, the identity
$\ds\ds_i^c(\psi\circ u)=u^*(\ds\dc\psi)$ gives
\[
 \Delta(\psi\circ u)
       =(\ds\dc\psi)_{u} (u_x,Ju_x)\ge0,
\]
with strict inequality wherever $\ds u\ne0$. The maximum principle
makes $\psi\circ u$ constant, which contradicts this strict inequality
at a regular point. This argument allows $\ds u(0)=0$.
The converse is immediate.
\end{proof}

Theorem~\ref{thm:main} rules out a simple strategy for proving
$H=\varnothing$ in real dimension eight. One cannot first prove
closedness locally from real analyticity, strong \NI\ and the existence
of a strictly $J$-plurisubharmonic function, and only then use
compactness to apply the maximum principle. Our example leaves open
a proof of closedness that uses compactness from the outset.

\section*{Use of artificial intelligence}
Emmanuel Mazzilli and ChatGPT (OpenAI) jointly developed the proofs
presented in this article. ChatGPT also assisted in checking the
arguments and in translating and editing the English text. The authors
take responsibility for the mathematical content.

\end{document}